\documentclass[11pt]{amsart}
\usepackage[T1]{fontenc}
\usepackage[utf8]{inputenc}
\usepackage{lmodern}
\usepackage{amsmath,amssymb,amsthm,amscd}
\usepackage[mathscr]{eucal}
\usepackage{xcolor}
\usepackage{bm}
\usepackage{comment}
\numberwithin{equation}{section}
\newtheorem{thm}{Theorem}[section]
\newtheorem{lemma}[thm]{Lemma}

\newtheorem{theorem}[thm]{Theorem}
\newtheorem{proposition}[thm]{Proposition}

\theoremstyle{definition}

\theoremstyle{remark}

\theoremstyle{definition}

\theoremstyle{remark}

\newcommand{\T}{\mathbb{T}}

\newcommand{\NN}{\mathbb N}
\newcommand{\CC}{\mathbb C}

\newcommand{\ZZ}{\mathbb Z}

\newcommand{\card}{{\rm card}}

\begin{document}

\title[hyperinvariant subspace problem]{On the AI's solution to the hyperinvariant subspace problem}
\author[V. M\"uller]{Vladimir M\"uller}
\address{Institute of Mathematics, Czech Academy of Sciences, \v{Z}itn\'a 25, 115 67 Prague, Czech Republic}
\email{muller@math.cas.cz}

\author[Y. Tomilov]{Yuri Tomilov}
\address{Institute of Mathematics, Polish Academy of Sciences, \'Sniadeckich 8, 00-656 Warsaw, Poland}
\address{Faculty of Mathematics and Computer Science, Nicolaus Copernicus University, Chopina 12/18, 87-100 Toru\'n, Poland}
\email{ytomilov@impan.pl}

\thanks{The research was supported by GA CR/NCN grant 25-15444K. The first author was supported by the Czech Academy of Sciences (RVO:67985840). The second author was supported by the NCN grant 2024/06/Y/ST1/00044. The second author was also partially supported by the NCN grant UMO-2023/49/B/ST1/01961 and the NAWA/NSF grant BPN/NSF/2023/1/00001.}
\subjclass[2020]{47A15}
\keywords{hyperinvariant subspace problem}
\date{}

\begin{abstract}
We revisit the recent AI-generated negative solution
to the hyperinvariant subspace problem and give a
shorter and more accessible proof, using simpler
explicit weights and a direct application of Domar's
theorem. We also show that the dyadic odometer in the
original construction can be replaced by an irrational
rotation, yielding a construction with continuous
weights.
\end{abstract}
\maketitle

\section{Introduction}
Let $H$ be a separable infinite-dimensional complex Hilbert space. Denote by $B(H)$ the set of all bounded linear operators on $H$.

The \emph{invariant subspace problem} is the question whether each $T\in B(H)$ has a proper nontrivial invariant subspace, i.e., whether there exists a closed subspace $M\subset H$ 
such that 
$TM\subset M$ and $M$ is different from $\{0\}$ and $H$.
The
question is still open. However, Open AI recently gave a negative answer to its weaker version, called the \emph{hyperinvariant subspace problem}.
The latter asks whether for each $T\in B(H)$ which is not a scalar multiple of the identity there exists a nontrivial closed subspace $M\subset H$ invariant for all operators commuting with $T$.



The original construction of OpenAI \cite{AI} is
ingenious, but the proof is rather involved and not
easy to follow. Our aim is to give a shorter and
more accessible proof, keeping the essential features
of the construction.

The main idea and the general scheme of the construction 
are due to OpenAI.
We use a realization of the dyadic odometer
on the unit interval and simpler explicit
weights. The invariant subspaces of the
corresponding bilateral shifts are determined
by a direct application of Domar's theorem.
The boundedness of the backward intertwiner
is established by different estimates, and
the final argument using ergodicity is simplified.

In the last section we show that the construction is quite flexible. In particular, we show that it is possible to replace the dyadic odometer used in the original construction by an irrational rotation.


Let $X=[0,1]$, let $\mathcal L$ be the Lebesgue
$\sigma$-algebra on $X$, and let $m$ denote the 
Lebesgue measure.
Let $K=\ell_2(\ZZ)$ with the standard orthonormal basis $(e_k)_{k\in\ZZ}$. Let 
$H=L^2([0,1],K)$.
The elements of \(H\) are equivalence classes of measurable functions \(f:[0,1]\to K\), identified up to equality almost everywhere,
such that
$$
\|f\|_H^2:=\int_0^1\|f(x)\|_K^2 {\rm d} m<\infty.
$$
Each $f\in H$ admits an expansion
$f=\sum_{k\in\ZZ}f_ke_k$, where $f_k\in L^2(0,1)$
and $f_k(x)=\langle f(x),e_k\rangle$ for all
$k\in\ZZ$ and almost all $x\in[0,1]$.
We use the cannonical identification
$L^2(X,K)\simeq \ell_2({\ZZ},L^2(X))$
given by
$f\mapsto (f_k)_{k\in\ZZ}$.




We construct an operator $S$ on $H$ without nontrivial
hyperinvariant subspaces as a bilateral weighted shift
with multiplication operators as weights. Let
$(\beta_j)_{j\in\ZZ}\subset L^\infty(X)$ be a sequence
of strictly positive functions satisfying
$\sup_{j\in\ZZ}\|\beta_j\|_{L^\infty(X)}<\infty$.
Define $S$ by
\begin{equation}\label{definition of S}
(Sf)(x)=
\sum_{k\in\ZZ}\beta_{k-1}(x)f_{k-1}(x)e_k
\end{equation}
for $f=\sum_{k\in\ZZ}f_ke_k\in H$ and almost all
$x\in X$.
For almost every $x\in X$, the corresponding
bilateral weighted shift $S_x:K\to K$ is given by
\[
S_xe_j=\beta_j(x)e_{j+1},\qquad j\in\ZZ.
\]
The functions $\beta_j$ will be chosen so that
$S_x$ satisfies the assumptions of the following
theorem of Domar \cite{D} for almost every $x\in X$.

\begin{theorem}
Let $A:\ell_2(\ZZ)\to\ell_2(\ZZ)$ be a weighted bilateral shift with positive weights $\eta_j\quad(j\in\ZZ)$. For $k\in\ZZ$ let $w_k=\prod_{j=0}^{k-1}\eta_j$ for all $k\ge 1$ and $w_k=\prod_{j=k}^{-1} \eta_j^{-1}$
for all $k\le 0$.
(Equivalently, $w_k=\|A^ke_0\|, k \in \mathbb Z,$ where
where, for $k<0$, $A^ke_0$ denotes the
unique preimage of $e_0$ under $A^{-k}$.) 
 Suppose the following conditions are satisfied:
\begin{itemize}
\item[(i)] the sequence $(\log w_k)$ is convex for $k\le 0$ and concave for $k\ge 0$;
\item [(ii)] $\sum_{k\ne 0}w_k^{1/k}<\infty$;
\item[(iii)] $\liminf_{k\to\infty} \frac{\log w_k}{k^2}<-\log 3$.
\end{itemize}
Then all subspaces invariant for $A$ are standard.
\end{theorem}

Recall that the standard subspaces of $\ell_2(\ZZ)$ are of the form $K_c=\bigvee_{j\ge c} e_j$ for some $c\in\ZZ\cup\{\infty\}\cup\{-\infty\}$\ \  $\bigl($if $c=\infty$ then $K_c=\{0\}$, if $c=-\infty$ then $K_c=\ell_2(\ZZ)$$\bigr)$.

\section{Odometer transformation}
Every number $x\in (0,1)$ can be written as a sum $x=\sum_{j=1}^\infty c_j 2^{-j}$ where $c_j\in\{0,1\}$ for all $j\ge 1$. For dyadic numbers, i.e. numbers of the form $k 2^{-n}$ for some $k,n\in\NN$, such an expression is not unique. For example, $2^{-1}=\sum_{j=2}^\infty 2^{-j}$. To avoid the ambiguity, we consider the set $X_0$ of numbers in $(0,1)$ which are not dyadic. Thus $X_0$ will be the set of all numbers $x=\sum_{j=1}^\infty c_j 2^{-j}$ with infinitely many coefficients $c_j$ equal to $1$ and infinitely many equal to $0$. The set of all dyadic numbers is countable, and hence of measure zero. 
We consider $X_0$ with the $\sigma$-algebra
induced by $\mathcal L$ and the restriction of
Lebesgue measure, still denoted by $m$.
Since $m(X\setminus X_0)=0$, restriction identifies
$L^2(X;K)$ with $L^2(X_0;K)$, and similarly
for $L^\infty(X)$.

We define the odometer transformation $\theta:X_0\to X_0$ in the following way.
For $x=\sum_{j=1}^\infty c_j2^{-j}\in X_0$ set $\theta x=\sum_{j=1}^\infty d_j2^{-j}$ where the coefficients $d_j$ are determined  as follows:

if $c_1=0$ then set $d_1=1$ and $d_j=c_j$ for all $j\ge 2$;

if $c_1=1=c_2=\cdots=c_k$ and $c_{k+1}=0$ for some $k\ge 1$, then set $d_1=\cdots=d_k=0$, $d_{k+1}=1$ and $d_j=c_j$ for all $j\ge k+2$.

Equivalently, if $x\in X_0$, $0<x<1/2$ then $\theta x=x+\frac{1}{2}$;

if $1-2^{-k}<x<1-2^{-k-1}$ then $\theta x=x-1+2^{-k}+2^{-k-1}$.


The sets
\[
(0,1/2)\cap X_0,\ 
(1-2^{-k},1-2^{-k-1})\cap X_0, 
\qquad k\geq1,
\]
form a measurable partition of $X_0$.
The transformation $\theta$ maps these sets
by translations onto
\[
(1/2,1)\cap X_0,\ 
(2^{-k-1},2^{-k})\cap X_0,
\qquad k\geq1,
\]
respectively. Since the images also partition
$X_0$, the transformation $\theta$ is a measurable
bijection with measurable inverse and preserves
$m$.  Moreover, $\theta$ is ergodic on
$(X_0,m)$, i.e., if $E\subset X_0$ is a measurable subset such that $\theta E\subset E$ then either $m(E)=0$ or $m(E)=1$. This is the standard property of the dyadic odometer, see e.g.
\cite[Section 3.8, Theorem 3.8.3]{Silva},
and also \cite[Section 17.4.2]{EFHN}.

For $m\in\NN$ define $T_m:X_0\to\{0,1,\dots,2^{m}-1\}$ by
$$
T_m\Bigl(\sum_{j=1}^\infty c_j2^{-j}\Bigr)=\sum_{j=1}^{m}c_j2^{j-1}.
$$
Note that 
\begin{equation}\label{theta+1}
T_m (\theta x)=T_m (x)+1
\end{equation} 
for all $x\in X_0, 0<x<1-2^{-m}$. For $x\in (1-2^{-m},1)$ we have $T_m (x)=2^m-1$ and $T_m(\theta x)=0$.
Obviously
$$
T_m(x)\le T_{m+1}(x)\le T_m(x)+2^m
$$
for all $x\in X_0$ and $m\in\NN$.

Identity (\ref{theta+1}) plays a fundamental role in
Section 4, where it yields the estimates
needed for the construction of the backward
intertwinner.



\section{Definition of $S$}
For $m\in\NN$ let $I_m=\{k\in\NN: 4^{m-1}\le k< 4^m\}$. For $k\in I_m$ and $x\in X_0$ define
$$
\alpha_k(x)=4k+5T_m(x)\qquad\hbox{and}
$$
$$
\gamma_k(x)=4k+5\bigl(2^m-T_m(x)\bigr).
$$
Set formally $\alpha_0(x)=\gamma_0(x)=0$. 
Define further
$$
\beta_k(x)=e^{-\alpha_k(x)}\quad(k>0),
$$
$$
\beta_0(x)=1,
$$
$$
\beta_k(x)=e^{-\gamma_{|k|}(x)}\quad(k<0).
$$
The functions $\beta_k(x)$ define operator $S:H\to H$ by (\ref{definition of S}).

Recall that for $x\in X_0$, $S_x:\ell_2(\ZZ)\to\ell_2(\ZZ)$ denotes the weighted bilateral shift defined by $S_xe_k=\beta_k(x)e_{k+1}\quad(k\in\ZZ)$.

\begin{proposition}
For each $x\in X_0$ the shift $S_x$ satisfies the assumptions of the Domar theorem. Consequently, all subspaces invariant for $S_x$ are standard.
\end{proposition}

\begin{proof}
Fix $x\in X_0$. Clearly $\sup_{k\in\ZZ}\beta_k(x)<\infty$, and so $S_x$ is a bounded linear operator. Moreover, $\beta_k(x)>0$ for all $k\in\ZZ$, and so $S_x$ is injective. Write $v_k(x)=\|S_x^ke_0\|\quad (k\in\ZZ)$. Hence $v_k(x)=\prod_{j=0}^{k-1}\beta_j(x)$ for $k\ge 0$ and $v_k(x)=\prod_{j=k}^{-1}\beta_j(x)^{-1}$ for all $k<0$.

Since the function $k\mapsto \alpha_k(x)$ is increasing, 
for $k\ge 0$ we have
$$
\log v_{k+2}(x)-\log v_{k+1}(x)
=\log\beta_{k+1}(x)=
-\alpha_{k+1}(x)
$$
$$
\le -\alpha_k(x)=
\log\beta_k(x)=\log v_{k+1}(x)-\log v_k(x).
$$
Hence the function $k\mapsto \log v_k(x)$ is concave for $k\ge 0$.

We have $\alpha_j(x)\ge 4j$ and $\beta_j\le e^{-4j}$ for all $j\ge 0$. Hence for $k> 0$, $v_k(x)\le e^{-4\sum_{j=0}^{k-1}j}=e^{-2k(k-1)}$ and
$$
\sum_{k>0}v_k(x)^{1/k}\le \sum_{k>0}e^{-2(k-1)}<\infty.
$$
Furthermore,
$$
\liminf_{k\to\infty}\frac{\log v_k}{k^2}\le\liminf_{k\to\infty}
\frac{-2k(k-1)}{k^2}=-2<-\log 3.
$$
Similar conditions are satisfied for $k<0$. We have 
$\gamma_{|k|}(x)\ge 4|k|$ and
$$
\beta_k(x)=e^{-\gamma_{|k|}(x)}\le  e^{-4|k|}=e^{4k}.
$$
Hence
$$
v_k(x)=\prod_{j=k}^{-1}\beta^{-1}_j(x)\ge
\prod_{j=k}^{-1}e^{-4j}
=
e^{2(|k|+1)|k|}=e^{2k^2-2k}
$$
and
$$
\sum_{k<0}v_k^{1/k}\le
\sum_{k<0}e^{2k-2}<\infty.
$$
Note that $\gamma_{k+1}(x)\ge\gamma_k(x)$ for all $k\ge 0$. This is clear if $k\ne 4^m-1$ for some $m\in\NN$. 
If $k=4^m-1$ and $k+1=4^m$ then
$$
2^m-T_m(x)\le 2^{m+1}-T_{m+1}(x)
$$
and so $\gamma_{k+1}(x)\ge\gamma_k(x)$.
For $k<0$ we have
$$
\log v_k(x)-\log v_{k-1}(x)=
\log\frac{v_k(x)}{v_{k-1}(x)}=
\log\beta_{k-1}(x)=-\gamma_{|k-1|}(x)
$$
$$
\le-\gamma_{|k|}(x)=\log\beta_{k}(x)=
\log\frac{v_{k+1}(x)}{v_k(x)}=
\log v_{k+1}-\log v_k(x).
$$
Hence the function $k\mapsto\log v_k(x)$ is convex for $k\le 0$.
\end{proof}

\section{Backward intertwiner}
The operator $S$ constructed in the last section has a large commutant. For each function $\varphi\in L^\infty(X)$, the multiplication operator $M_\varphi:H\to H$ defined by $(M_\varphi f)(x)=\varphi(x)f(x)$ for all $f\in H$ commutes with $S$.

In this section we construct another operator commuting with $S$. It will be a composition of a backward weighted shift with operator weights and the transformation induced by $\theta$. More precisely, we construct positive functions $b_k\in L^\infty(X)\quad(k\in\ZZ)$ such that $\sup_{k\in\ZZ}\|b_k\|_{L^\infty(X)}<\infty$ and the operator $V\in B(H)$ defined by 
\begin{equation}\label{definition of V}
(Vf)(\theta x)=\sum_{k\in\ZZ}b_{k+1}(x)\langle f(x),e_{k+1}\rangle e_k
\end{equation}
for all $f\in H$ and almost all $x\in X_0$ commutes  with $S$. Since $\theta$ preserves $m$, this formula
is independent of the representatives of $f$.

For $k\in\ZZ$, $f\in H$ and almost all $x\in X_0$ we have
$$
\bigl\langle (VSf)(\theta x),e_k\bigr\rangle= b_{k+1}(x)\bigl\langle (Sf)(x),e_{k+1}\bigr\rangle=b_{k+1}(x)\beta_k(x)\bigl\langle f(x),e_k\bigr\rangle
$$
and
$$
\bigl\langle (SVf)(\theta x), e_k\bigr\rangle= \beta_{k-1}(\theta x)\bigl\langle (Vf)(\theta x), e_{k-1}\bigr\rangle= \beta_{k-1}(\theta x) b_k(x)\bigl\langle f(x), e_k\bigr\rangle.
$$
For the commutativity relation $VS=SV$ is thus sufficient to find positive functions $b_k:X_0\to\CC, \ k\in\ZZ$, such that 
\begin{equation}
\label{definition of b}
b_{k+1}(x)\beta_k(x)=b_k(x)\beta_{k-1}(\theta x)
\end{equation}
for all $x\in X_0$ and $k\in\ZZ$. Thus 
$$
b_{k+1}(x)=b_k(x)\frac{\beta_{k-1}(\theta x)}{\beta_k(x)}
$$
and
$$
b_k(x)=b_{k+1}(x)\frac{\beta_k(x)}{\beta_{k-1}(\theta x)}
$$
for all $k\in\ZZ$ and $x\in X_0$.

For $k>0$, (\ref{definition of b}) means by induction
$$
b_k(x)=b_0(x)\cdot\prod_{j=0}^{k-1}\frac{\beta_{j-1}(\theta x)}{\beta_j(x)}.
$$
Similarly, for $k<0$ we have
$$
b_k(x)=b_0(x)\cdot\prod_{j=k}^{-1}\frac{\beta_j(x)}{\beta_{j-1}(\theta x)}.
$$
Hence for a fixed function $b_0:X_0\to\CC$ the functions $b_k\quad (k\in\ZZ)$ are uniquely determined by (\ref{definition of b}). We write $b_k(x)=b_0(x)\widetilde b_k(x)$ for all $k\in\ZZ$ and $x\in X_0$.

Let $n\in\NN$. In the following estimates, all suprema
over $x$ are understood to be restricted
to $X_0$. We show that
\begin{equation}\label{positive}
\sup_{x<1-2^{-n}}\ \sup_{k\ge 1}\ \widetilde b_k(x)<\infty.
\end{equation}
It is sufficient to show
$$
\sup_{x<1-2^{-n}}\ \sup_{k\ge 1}\ \log\widetilde b_k(x)<\infty,
$$
where
$$
\begin{aligned}
\log\widetilde b_k(x)&=
\log\prod_{j=0}^{k-1}\frac{\beta_{j-1}(\theta x)}{\beta_j(x)}=
\sum_{j=0}^{k-1}\bigl(\log\beta_{j-1}(\theta x)-\log\beta_j(x)\bigr)\cr
&=\sum_{j=1}^{k-1}\bigl(-\alpha_{j-1}(\theta x)+\alpha_j(x)\bigr) +\bigl(\log\beta_{-1}(\theta x)-\log\beta_0(x)\bigr)
\cr
&=\sum_{j=1}^{k-1}\bigl(\alpha_j(x)-\alpha_{j-1}(\theta x)\bigr) +\log\beta_{-1}(\theta x).
\end{aligned}
$$
Since obviously
$$
\sup_{x\in X_0}\ \sup_{1\le k\le 4^{n-1}}\sum_{j=1}^k\bigl(\alpha_j(x)-\alpha_{j-1}(\theta x)\bigr)<\infty,
$$
it is sufficient to show
$$
\sup_{x<1-2^{-n}}\ \sup_{k>4^{n-1}}\sum_{j=4^{n-1}+1}^k\bigl(\alpha_j(x)-\alpha_{j-1}(\theta x)\bigr)<\infty.
$$
Note that if $j, j-1\in I_m$ for some $m\ge n$ and $x\in(0,1-2^{-n})$, then $T_m(\theta x)=T_m (x)+1$. For such $j$ we have
$$ 
\alpha_j(x)-\alpha_{j-1}(\theta x)=-1.
$$
If $j=4^m$ for some $m\ge n,$ then 
$$
\begin{aligned}
\alpha_j(x)-\alpha_{j-1}(\theta x)
&=4+5T_{m+1}(x)-5T_m(\theta x)\cr
&\le 4+5T_{m+1}(x)
\le 4+5 (2^{m+1}-1)\le 10\cdot 2^m.
\end{aligned}
$$
We have 
$$
\card\{m: 4^m\le k\}\le \log_4(k)
$$
and
$$
\sum_{m: 4^m\le k
\atop m\ge n}\bigl(\alpha_{4^m}(x)-\alpha_{4^m-1}(\theta x)\bigr)\le
10\cdot\sum_{m: 4^m\le k} 2^m\le 20\sqrt{k}.
$$
Hence
$$
\begin{aligned}
&\sup_{x<1-2^{-n}}\ \sup_{k> 4^{n-1}}\sum_{j=4^{n-1}+1}^k\bigl(\alpha_j(x)-\alpha_{j-1}(\theta x)\bigr)\cr
&\le
\sup_{k>4^{n-1}}\bigl(
 -(k-4^{n-1}-\log_4 k)+20\sqrt{k}\bigr)<\infty.
\end{aligned}
$$
This proves (\ref{positive}).

Similar estimates can be shown also for negative indices $k$. We show 
\begin{equation}\label{negative}
\sup_{x<1-2^{-n}}\ \sup_{k\le 0}\ \widetilde b_k(x)<\infty.
\end{equation}
It is sufficient to show
$$
\sup_{x<1-2^{-n}}\ \sup_{k\le 0}\ \log\widetilde b_k(x)<\infty,
$$
where
$$
\log\widetilde b_k(x)=
\log\prod_{j=k}^{-1}\frac{\beta_{j}(x)}{\beta_{j-1}(\theta x)}=
\sum_{j=k}^{-1}\bigl(\log\beta_{j}(x)-\log\beta_{j-1}(\theta x)\bigr)
$$
$$
=\sum_{j=k}^{-1}\bigl(\gamma_{|j-1|}(\theta x)-\gamma_{|j|}(x)\bigr)
$$
Since obviously
$$
\sup_{x\in X_0}\ \sup_{0\ge k\ge -4^n}\sum_{j=k}^{-1}\bigl(\gamma_{|j-1|}(\theta x)-\gamma_{|j|}(x)\bigr)<\infty,
$$
it is sufficient to show
$$
\sup_{x<1-2^{-n}}\ \sup_{k< -4^{n}}\sum_{j=k}^{-4^n-1}\bigl(\gamma_{|j-1|}(\theta x)-\gamma_{|j|}(x)\bigr)
$$
$$
=
\sup_{x<1-2^{-n}}\ \sup_{k> 4^{n}}\sum_{j=4^n+1}^{k}\bigl(\gamma_{j+1}(\theta x)-\gamma_{j}(x)\bigr)
<\infty.
$$
Note that if $j, j+1\in I_m$ for some $m\ge n$ then $T_m(\theta x)=T_m (x)+1$. For such $j$ we have
$$ 
\gamma_{j+1}(\theta x)-\gamma_{j}(x)=-1.
$$
If $j=4^m-1$ for some $m\ge n$ then 
$$ 
\begin{aligned}
&\gamma_{j+1}(\theta x)-\gamma_{j}(x)=
4+5\cdot 2^m-5T_{m+1}(\theta x)+5 T_{m}(x)\cr
\le &4+5\cdot 2^m+5T_{m}(x)
\le 
4+5\cdot 2^m+5(2^{m}-1)\le 10\cdot 2^m.
\end{aligned}
$$
Again
$$
\card\{m: 4^m\le k+1\}\le \log_4(k+1)
$$
and
$$
\sum_{m: 4^m\le k+1\atop m\ge n}\bigl(\gamma_{4^m}(\theta x)-\gamma_{4^m-1}(x)\bigr)\le
10\cdot\sum_{m: 4^m\le k+1} 2^m\le 20\sqrt{k+1}.
$$
Hence
$$
\sup_{x<1-2^{-n}}\ \sup_{k> 4^{n}}\sum_{j=4^n+1}^{k}\bigl(\gamma_{j+1}(\theta x)-\gamma_{j}(x)\bigr)
$$
$$
\le
\sup_{k>4^n}\bigl(-\bigl(k-4^{n}-\log_4 (k+1)\bigr)+20\sqrt{k+1}\bigr)<\infty.
$$
This proves (\ref{negative}).

Hence for each $n\in\NN$, $C_n:=\sup_{x<1-2^{-n}}\sup_{k\in\ZZ}\tilde b_k(x)<\infty$.
Set $b_0(x)=C_n^{-1}$ for $x\in(1-2^{-n+1},1-2^{-n})\cap X_0$. 
By the definition of $C_n$, one has $b_k(x)=C_n^{-1}\tilde b_k(x)\le 1$ for the indicated values of $x$.
Thus the functions $b_k$ given by (\ref{definition of b}) satisfy 
$$
\sup_{k\in\ZZ}\ \sup_{x\in X_0}b_k(x)\le 1.
$$
We conclude that the mapping $V$ defined by (\ref{definition of V}) is a bounded linear operator on $H$ commuting with $S$.

\section{Hyperinvariant subspace problem}
The next lemma is well-known.
\begin{lemma}\label{lemma}
Let $L$ be a closed subspace of $H$ such that
$\varphi L\subseteq L$ for every
$\varphi\in L^\infty(X)$.
Then the orthogonal projection $P$ onto $L$
has the representation
\[
(Pf)(x)=P_xf(x),\qquad f\in H,
\]
where $P_x$ is an orthogonal projection on $K$
for almost every $x\in X$, and the mapping
$x\mapsto P_xu$ is measurable for every $u\in K$.
\end{lemma}
For the proof see e.g. \cite[Theorem~2.4 and
Proposition~2.2]{Bownik}. In the weaker form sufficient
for our applications, this can also be found in \cite[p.7, Theorem 1]{Helson86}
combined with \cite[Lecture VII]{Helson64}.

\begin{theorem}
Let $L$ be a hyperinvariant subspace for $S$. Then either $L=\{0\}$ or $L=H$.
\end{theorem}

\begin{proof}
Let $L\subset H$ be a subspace hyperinvariant for $S$ and let $P$ be the orthogonal projection on $L$. Since for each $\varphi\in L^\infty(0,1)$ the multiplication operator $M_\varphi$ is commuting with $S$ and $M_\varphi^*=M_{\overline\varphi}$, $L$ is a reducing subspace for each $M_\varphi$ and $PM_\varphi=M_\varphi P$. Hence $\varphi L\subset L$ for all $\varphi\in L^\infty(0,1)$.

By Lemma \ref{lemma}, there are orthogonal projections $P_x$ on $K$ for almost all $x\in X$ such that the mapping
$x\mapsto P_xu$ is measurable for every $u\in K$ and
\[
(Pf)(x)=P_xf(x),\qquad f\in H.
\]

The subspace $L$ is invariant for $S$, and so we have $(I-P)SP=0$. 
Since $S$ and $P$ act fibrewise, this implies
$S_x(\operatorname{ran}P_x)
\subseteq\operatorname{ran}P_x$
for almost every $x$.
Since $S_x$ satisfies the conditions of the Domar theorem for almost all $x$, the range of $P_x$ is a standard subspace. 

Since $L$ is invariant also for $V$, we have $(I-P)VP=0$. 
From the definition of $V$ it then follows that
$
V_x(\operatorname{ran}P_x)
\subseteq\operatorname{ran}P_{\theta x}
$
for almost every $x$,
where $V_xe_k=b_k(x)e_{k-1}$ for all $k\in\ZZ$.
For $c\in \ZZ$ let $E_c=\{x\in X: e_c\in \operatorname{ran}P_x\}$. The set $E_c$ is measurable since $x\in E_c$ if and only if 
$\langle P_xe_c,e_c\rangle=1$.

If $x\in E_c$ then $V_xe_c\in\operatorname{ran}P_{\theta x}$. Since $b_j(x)>0$ for all $j\in\ZZ$, by the definition of $V_x$ we have $e_{c-1}\in\operatorname{ran}P_{\theta x}$, and so $\theta x\in E_{c-1}$.
Hence

$$
\theta E_c\subseteq E_{c-1}\subseteq E_c
$$
up to null sets. Since $\theta$ preserves measure,
$m(E_c)=m(E_{c-1})$ and $E_c$ is invariant 
modulo null sets. Moreover, by the ergodicity of $\theta$, we have
$m(E_c)\in\{0,1\}$ for every $c\in\mathbb Z$.
As these measures are equal for all $c$,
they are either all zero or all one.
In the first case,
$$
m\left(\bigcup_{c\in\mathbb Z}E_c\right)=0.
$$
Hence $\operatorname{ran}P_x=\{0\}$ almost everywhere, and so $L=\{0\}$.

In the second case,
$$
m\left(\bigcap_{c\in\mathbb Z}E_c\right)=1.
$$
Hence $\operatorname{ran}P_x=K$ almost everywhere, and so $L=H$.

Consequently, either $L=\{0\}$ or $L=H$.


\end{proof}

\section{Irrational rotations}
The construction of an operator without nontrivial hyperinvariant subspaces is quite flexible. It is possible to modify the weights defining both $S$ and $V$ in various ways. In this section we indicate that it is also possible to replace the dyadic odometer by another familiar ergodic transformation --- the irrational rotation.
We use the parallel notation in order to stress that the construction is quite analogous.

Let $X=\T=\{z\in\CC: |z|=1\}$ be the unit circle with the normalized Lebesgue measure $m$. Fix $\lambda\in \T$, $\lambda=e^{2\pi i\alpha}$, where $\alpha 
$ is irrational. Let $K=\ell_2(\ZZ)$ with the standard orthonormal basis $(e_k)_{k\in\ZZ}$. Let $H=L^2(\T,K)$.

Let the irrational rotation $R:\T\to \T$ be defined by $R x=\lambda x,\ x\in \T$. Clearly $R$ is measure preserving and ergodic.

Let $d$ denote the geodesic distance on $\T$, measured as the length of the shorter arc.
In particular, $0\le d(x,y)\le\pi$. Put
\[
 g(x):=\frac{d(x,1)}{\pi}, \qquad x \in \mathbb T.
\]
Then $g:\T\to[0,1]$ is continuous and $g^{-1}(0)=\{1\}$. For $t\ge0$ define
\begin{equation}\label{eq:ht}
 h_t(x):=\min_{j\ge0}\bigl(j+t g(R^{-j}x)\bigr), \qquad x \in \mathbb T.
\end{equation}
(The minimum is attained, since the term $j=0$ is at most $t$ and all terms with $j>t$ exceed it.)
\begin{lemma}\label{lem:h}
For every $t\ge 0,$ the function $h_t$ is continuous on $\mathbb T$, $0\le h_t\le t$, and, if $v\ge t$, then
\begin{equation}\label{eq:lipschitz}
 0\le h_v(x)-h_t(x)\le v-t, \qquad x\in\T.
\end{equation}
Furthermore,
\begin{equation}\label{eq:recursion}
 h_t(Rx)=\min\{t g(Rx),1+h_t(x)\},\qquad
 \frac{\|h_t\|_\infty}{t}\rightarrow0, t\to\infty.
\end{equation}
Consequently, for every compact $E\subset\T\setminus\{\lambda^{-1}\}$,
\begin{equation}\label{eq:increment}
 h_t(Rx)=h_t(x)+1, \qquad x\in E,
\end{equation}
for all sufficiently large $t$.
\end{lemma}

\begin{proof}
For $j\ge0$, $t\ge0$, and $x\in\T$, write
\[
 F_{j,t}(x)=j+t g(R^{-j}x).
\]
Since $0\le g\le1$, we have
\[
 F_{j,t}(x)\ge j\ge0,
 \qquad F_{0,t}(x)=tg(x)\le t.
\]
Consequently, if $j>t$, then $F_{j,t}(x)>F_{0,t}(x)$.
Thus
\[
 h_t(x)=\min_{0\le j\le\lfloor t\rfloor}F_{j,t}(x).
\]
The minimum is attained, and it is taken over finitely many
continuous functions of $x$. Therefore $h_t$ is continuous, and
$0\le h_t(x)\le t$ for every $x\in\T$.

Let $v\ge t$. For every $j\ge0$ and $x\in\T$,
\[
 F_{j,v}(x)-F_{j,t}(x)
   =(v-t)g(R^{-j}x)\ge0.
\]
Taking minima shows that $h_v(x)\ge h_t(x)$.
Choose an index $j=j(t,x)$ for which
$F_{j,t}(x)=h_t(x)$. Using the same index in the
minimum defining $h_v(x)$ gives
\[
 h_v(x)\le F_{j,v}(x)
 =F_{j,t}(x)+(v-t)g(R^{-j}x)
\le h_t(x)+v-t.
\]
This establishes \eqref{eq:lipschitz}.

To prove \eqref{eq:recursion}, we apply \eqref{eq:ht} at $Rx$ and
separate the index $j=0$.  
Writing $k=j-1$, we obtain
\[
 \begin{aligned}
 h_t(Rx)
 &=\min\left\{tg(Rx),
   \min_{j\ge1}\bigl(j+t g(R^{-j}(Rx))\bigr)\right\}\\
 &=\min\left\{tg(Rx),
   1+\min_{k\ge0}\bigl(k+t g(R^{-k}x)\bigr)\right\}\\
 &=\min\{tg(Rx),1+h_t(x)\}.
 \end{aligned}
\]

We next prove the uniform estimate
\begin{equation}\label{eq:uniform-h-control}
 \text{for each }\varepsilon>0\text{ there exists }J\in\mathbb N
 \text{ such that }
  h_t(x)\le J+\varepsilon t
 \quad(x\in\T,\ t\ge0).
\end{equation}
Fix $\varepsilon>0$ and choose an integer $N>2/\varepsilon$.
By the pigeonhole principle, applied to the fractional parts of
$0,\alpha,\ldots,N\alpha$, there exists $1\le q\le N$ such that
\[
 0<\delta:=\min_{k\in\mathbb Z}|q\alpha-k|
    <\frac1N<\frac{\varepsilon}{2}.
\]

The strict positivity follows from the irrationality of $\alpha$.
Choose $\sigma\in\{-1,1\}$ such that
$q\alpha\equiv\sigma\delta\pmod1$, and put
\[
 L:=\lceil1/\delta\rceil,\qquad J:=qL.
\]
For $x=e^{2\pi i y}\in\T$, find $u\in[0,1)$ 
such that  $u\equiv\sigma y\pmod1$
and set
$l:=\lfloor u/\delta\rfloor$. Then $0\le l\le L$ and
\[
 d(x,\lambda^{lq})
 =2\pi\min_{k\in\mathbb Z}|y-lq\alpha-k|
 \le2\pi(u-l\delta)<2\pi\delta.
\]

Taking $j=lq\le J$ and using rotation invariance of
$d$, we obtain
\[
 g(R^{-j}x)
  =\frac{d(R^{-j}x,1)}{\pi}
  =\frac{d(x,\lambda^j)}{\pi}
  \le2\delta<\varepsilon.
\]
Employing \eqref{eq:ht} with this $j$ yields
\[
 0\le h_t(x)\le j+t g(R^{-j}x)
 \le J+\varepsilon t,\qquad 
 x\in\T,\ t\ge0,
\]
and thus proves \eqref{eq:uniform-h-control}. In particular, for
$t>0$,
\[
 0\le\frac{\|h_t\|_\infty}{t}
 \le\varepsilon+\frac Jt.
\]
Since $J$ depends only on $\varepsilon$ and $\alpha$,
we obtain
\[
 \limsup_{t\to\infty}\frac{\|h_t\|_\infty}{t}
 \le\varepsilon.
\]
Since the choice of $\varepsilon>0$ is arbitrary, the second
assertion in \eqref{eq:recursion} is proved.

Finally, let $E$ be a nonempty compact subset of
$\T\setminus\{\lambda^{-1}\}$. Since $Rx\ne1$ for
$x\in E$ and $g$ vanishes only at $1$, the number
\[
 c_E:=\min_{x\in E}g(Rx)
\]
is positive. Let  $J$ be given by \eqref{eq:uniform-h-control}
with $\varepsilon=c_E/2$. For every $x\in E$,
\[
 1+h_t(x)\le1+J+\frac{c_E}{2}t.
\]
If $t>2(J+1)/c_E$, then
\[
 1+h_t(x)<c_Et\le t g(Rx)
 \qquad(x\in E).
\]

The second entry of the minimum in 
\eqref{eq:recursion}
 is therefore strictly smaller than the first,
so $h_t(Rx)=1+h_t(x)$ for all $x\in E$. The assertion
is trivial when $E$ is empty. This completes the proof
of \eqref{eq:increment}.
\end{proof}

Now, set $t_0:=0$, $t_n:=\sqrt n$ for $n\ge1$, and put
\[
 p_n:=h_{t_n},\qquad q_n:=t_n-h_{t_n}, \qquad n\ge0.
\]
By Lemma~\ref{lem:h}, $p_n,q_n$ are continuous and nonnegative on $\mathbb T$ for all $n$, nondecreasing in $n$, and
\begin{equation}\label{eq:steps}
 0\le p_n-p_{n-1},\ q_n-q_{n-1}\le \sqrt n-\sqrt{n-1}, \qquad n \ge 1.
\end{equation}
Define
\begin{equation}\label{eq:beta}
 \beta_0=1,\qquad
 \beta_n(x):=e^{-4n-5p_n(x)},\qquad
 \beta_{-n}(x):=e^{-4n-5q_n(x)}\quad n\ge1.
\end{equation}

For $x\in X$ define $S_x:\ell_2(\ZZ)\to\ell_2(\ZZ)$ by $S_xe_k=\beta_k(x)e_{k+1}$. 
Since $p_n$ and $q_n$ are nondecreasing in $n$ and
$\beta_{\pm n}(x)\le e^{-4n}$ for all $n\ge1$
and $x\in X$, the proof of Proposition~3.1 shows
that $S_x$ satisfies the conditions of Domar's
theorem for every $x\in X.$

Let $S:H\to H$ be defined by
$$
(Sf)(x)=S_x(f(x))\qquad x\in X, f\in H.
$$
As before, $S$ commutes with all multiplicative operators $M_\varphi:H\to H, \ \varphi\in L^\infty(X)$ defined by $M_\varphi f=\varphi f,\ \ f\in H$.
Moreover one can construct a backward intertwiner $V:H\to $ commuting with $S$.
The operator $V$ is defined by
$$
(Vf)(R x)=V_xf(x),\qquad f\in H,x\in X,
$$
where $V_x:\ell_2(\ZZ)\to \ell_2(\ZZ)$ is defined by $(V_xf)e_k=b(x)e_{k-1}$ for some continuous functions $b_k:X\to\CC,\ \ k\in\ZZ$.

As in the case of the odometer transformation one can show that $S$ has no nontrivial hyperinvariant subspaces.

Moreover, the weights $\beta_k$ and $b_k$ converge
uniformly to zero on $\mathbb T$ as $|k|\to\infty$.
For $b_k$, this follows from the locally uniform
convergence outside $\{\lambda^{-1}\}$ and the estimate
$b_k(x)\le g(Rx)$ for all $x\in X$ and $k\in\mathbb Z$. Thus $S_x$ and $V_x$ can be
approximated in operator norm, uniformly in $x$,
by finite-rank operators depending continuously on $x$.
Consequently, $S_x$ and $V_x$ are compact for every
$x\in\mathbb T$, and the mappings $x\mapsto S_x$ and
$x\mapsto V_x$ are continuous in the operator norm.

We note that irrational rotations were also used
in another recent AI-generated construction concerning
invariant projections in the hyperfinite type
$\mathrm{II}_1$ factor \cite{AIrotation},
but not in the original construction in \cite{AI}.

\end{document}